\documentclass[11pt,a4paper,reqno]{amsart}

\usepackage{cmap}
\usepackage[T1]{fontenc}
\usepackage[utf8]{inputenc}
\usepackage[english]{babel}
\usepackage{textcase}
\usepackage{amssymb}
\usepackage{microtype}
\usepackage[width=150mm,height=230mm,centering]{geometry}
\usepackage[unicode,hidelinks,hypertexnames=false]{hyperref}
\hypersetup{pdftitle={Uniform norms of Faber polynomials on curves with corners},pdfauthor={Egor Starovoitov},pdflang={en}}

\theoremstyle{plain}
\newtheorem{theorem}{Theorem}
\newtheorem{citedtheorem}{Theorem}

\newtheorem*{theoremprime}{Theorem~1\ensuremath{^{\prime}}}
\newtheorem{lemma}{Lemma}
\newcommand{\lemref}[1]{\hyperref[lem:#1]{Lemma~\ref*{lem:#1}}}
\newcommand{\lemnum}[1]{\hyperref[lem:#1]{\ref*{lem:#1}}}
\newcommand{\proofpage}[1]{\hyperref[proof:#1]{proof on p.~\pageref*{proof:#1}}}
\newcommand{\lemfirst}[1]{\lemref{#1} (\proofpage{#1})}
\newcommand{\theorema}{\hyperref[thm:mrw]{Theorem~\ref*{thm:mrw}}}
\newcommand{\theoremprimeRef}{\hyperref[thm:prime]{Theorem~$1'$}}

\title[Uniform norms of Faber polynomials on curves with corners]{Uniform norms of Faber polynomials on curves~with~corners}
\author{Egor Starovoitov}
\address{Faculty of Computer Science, HSE University, Moscow, Russia}
\email{esstarovoytov@edu.hse.ru}
\date{}

\begin{document}
\begin{abstract}
Let $\Gamma$ be a Jordan curve consisting of finitely many Dini-smooth arcs
that meet at points $z_1,\dots,z_l$ with respective exterior angles
$\lambda_1\pi,\dots,\lambda_l\pi$, where $l\geqslant1$ and $0<\lambda_j<2$
for $j=1,\dots,l$. Let $E_\lambda(z):=\sum\limits_{k=0}^\infty\frac{z^k}{\Gamma(1+\lambda k)}$ denote the Mittag-Leffler function and set
\begin{equation*}
M_\lambda=\lambda\sup_{y\in\mathbb R}|E_\lambda((iy)^\lambda)|,
\qquad 0<\lambda<2.
\end{equation*}
For the normalized Faber polynomials $\widehat F_n$ of the compact set
bounded by $\Gamma$, we prove that
\begin{equation*}
\lim_{n\to\infty}\sup_{z\in\Gamma}|\widehat F_n(z)|
=\max_{1\leqslant j\leqslant l}M_{\lambda_j}.
\end{equation*}
For $0<\lambda<1$ we have $1<M_\lambda<\min\{3/2,2-\lambda\}$,
while for $1\leqslant\lambda<2$ we have $M_\lambda=\lambda$.

We also prove a local version of this result. For each $j$ such that
$0<\lambda_j<1$ and every sufficiently small $\rho>0$,
\begin{equation*}
\lim_{n\to\infty}\sup_{\substack{z\in\Gamma\\|z-z_j|\leqslant\rho}}
|\widehat F_n(z)|=M_{\lambda_j}.
\end{equation*}
\end{abstract}
\maketitle

We denote by $\overline{\mathbb C}=\mathbb C\cup\{\infty\}$ the one-point
compactification of the complex plane.
For $z\in\mathbb C$ and $\rho>0$, let $D(z,\rho)$ and $\overline D(z,\rho)$
denote the open and closed disks of radius $\rho$ centered at $z$, respectively.
We write $\mathbb D=D(0,1)$ for the open unit disk.
Given a continuous function $f$ on a nonempty compact set $S\subset\mathbb C$,
we write
\begin{equation*}
\|f\|_S:=\sup_{z\in S}|f(z)|
\end{equation*}
for the uniform norm of $f$ on $S$.

A Jordan arc is called \emph{Dini-smooth} if it admits a regular
$C^1$ parametrization whose derivative has a modulus of continuity
$\omega$ satisfying
$$
\int_0^1\frac{\omega(t)}{t}\,dt<\infty.
$$
A Jordan curve $\Gamma$ is called \emph{piecewise Dini-smooth}
if it consists of finitely many Dini-smooth arcs.

We adopt the terminology of Mi\~na-D\'iaz, Rubin, and Wennman~\cite[p.~3]{1}
and call the points $z_1,\dots,z_l$ where adjacent arcs meet the
\emph{corners} of $\Gamma$. Let $K$ be the closure of the bounded component of $\overline{\mathbb{C}} \setminus \Gamma$,
and let $\Omega$ be the component of $\overline{\mathbb{C}} \setminus \Gamma$ containing $\infty$. We denote the exterior angle at $z_j$ by
$\lambda_j\pi$, measured in $\Omega$. This convention includes cusps
($\lambda_j=0$ or $\lambda_j=2$) and flat corners ($\lambda_j=1$).

Let
\begin{equation*}
\widehat\Phi:
\Omega
\longrightarrow
\overline{\mathbb{C}}\setminus\overline{\mathbb{D}}
\end{equation*}
be the exterior conformal map normalized by
\begin{equation*}
\widehat\Phi(\infty)=\infty, \qquad \lim_{z \to \infty} \frac{\widehat{\Phi}(z)}{z} > 0.
\end{equation*}
The Faber polynomial $\widehat F_n$ of $K$ is the polynomial part of the Laurent
expansion of $\widehat\Phi^n$ at infinity.

In 1999, I.~E.~Pritsker~\cite[Theorem~1.1]{2} established pointwise asymptotics
at corners for weighted Faber polynomials under suitable smoothness assumptions.
For piecewise analytic boundaries satisfying additional assumptions,
E.~Mi\~na-D\'iaz~\cite[Theorems~2.3 and~2.4]{3} obtained quantitative estimates
for the error terms at the corners and uniform asymptotic expansions on compact
subsets of the boundary away from the corners.
These estimates do not cover the case of points
approaching a corner with exterior angle less than $\pi$ as the degree increases.

\begin{citedtheorem}[Mi\~na-D\'iaz, Rubin, and Wennman~{\cite[Theorem~2]{1}}]\label{thm:mrw}
Let $\Gamma$ be a piecewise Dini-smooth curve with $l\geqslant1$ corners
$z_1,\dots,z_l$ and associated exterior angles $\lambda_1\pi,\dots,\lambda_l\pi$.
With the quantities
\begin{equation*}
\Lambda_k:=\max\{\lambda_k,2-\lambda_k\},\qquad k=1,2,\dots,l,
\end{equation*}
we have
\begin{equation}\tag{A.1}
\limsup_{n\to\infty}\|\widehat F_n\|_\Gamma
\leqslant\max_{1\leqslant k\leqslant l}\Lambda_k.
\end{equation}
Additionally,
\begin{equation}\tag{A.2}\label{eq:mrw-pointwise}
\lim_{n\to\infty}\widehat\Phi(z)^{-n}\widehat F_n(z)=
\begin{cases}
1, & z\in\Gamma\setminus\{z_1,\dots,z_l\},\\
\lambda_k, & z=z_k,\quad k=1,\dots,l,
\end{cases}
\end{equation}
the limit in~\eqref{eq:mrw-pointwise} holding uniformly on compact subsets of
$\Gamma\setminus\{z_1,\dots,z_l\}$.
\end{citedtheorem}

Write $\Lambda:=\max_{1\leqslant k\leqslant l}\Lambda_k$.
The authors note that the exact value of the limit superior was unknown
to them when $\Lambda\ne\lambda_j$ for every $j$.
When $0<\lambda_j<1$, the limit of $|\widehat F_n|$ at the corner itself
is less than one, whereas at every fixed smooth point it is one.
Since the convergence is uniform on compact sets containing no corners,
any persistent excess of the local norm over one must come from points
approaching the corner as the degree increases.

In this paper we prove that the norms of the Faber polynomials converge
for piecewise Dini-smooth Jordan curves without cusps. We express the limit
in terms of the exterior angles and the Mittag-Leffler function
$E_\lambda(z):=\sum\limits_{k=0}^\infty\frac{z^k}{\Gamma(1+\lambda k)}$.
Set
$$
M_\lambda:=\lambda\sup_{y\in\mathbb R}|E_\lambda((iy)^\lambda)|,\qquad 0<\lambda<2.
$$
We use the principal branch for $(iy)^\lambda$ and set $0^\lambda=0$.

\begin{theorem}\label{thm:main}
Let $\Gamma$ be a piecewise Dini-smooth Jordan curve whose only nonsmooth
points are corners $z_1, \dots, z_l$ with exterior angles $\lambda_{1}\pi,\dots,\lambda_{l}\pi$,
where $l \geqslant 1$ and $0<\lambda_j<2$ for $j=1,\dots,l$.
Then the norms converge, and
\begin{equation*}
\lim_{n\to\infty}\|\widehat F_n\|_\Gamma=\max_{1\leqslant j\leqslant l}M_{\lambda_j},
\end{equation*}
where
\begin{equation*}
\begin{cases}
1<M_\lambda<3/2, & 0<\lambda\leqslant 1/2,\\
1<M_\lambda<2-\lambda, & 1/2<\lambda<1,\\
M_\lambda=\lambda, & 1\leqslant\lambda<2.
\end{cases}
\end{equation*}
\end{theorem}

In particular, \hyperref[thm:main]{Theorem~\ref*{thm:main}} confirms the prediction made in~\cite{1} that
for the circular lune $C_{1/2}$
$$1<\varlimsup_{n\to\infty}\|\widehat F_n\|_{C_{1/2}}<3/2.$$

If $\lambda_j\geqslant1$ for every $j$, the identity
$\lim\limits_{n\to\infty}\|\widehat F_n\|_\Gamma=\max_j\lambda_j$
follows directly from \theorema.
Thus the main contribution of this paper is the following result.

\begin{theoremprime}\leavevmode\phantomsection\label{thm:prime}%
Let $\Gamma$ be a piecewise Dini-smooth Jordan curve and let $z_{0} \in \Gamma$
be a corner with exterior angle $\lambda \pi$, where $0<\lambda<1$.
Let $\psi=\widehat\Phi^{-1}$ be the inverse exterior map and suppose that
$\psi(e^{i\theta_0})=z_0$.

Then, as $n\to\infty$,
\begin{equation*}
e^{-in\theta_0}\widehat F_n\!\left(\psi(e^{i(\theta_0+y/n)})\right)
\longrightarrow \lambda E_\lambda((iy)^\lambda)
\end{equation*}
uniformly for $y$ in compact subsets of $\mathbb R$.

Moreover, for every sufficiently small $\rho>0$,
\begin{equation*}
\lim\limits_{n\to\infty}\sup_{\substack{z\in\Gamma\\|z-z_0|\leqslant \rho}}|\widehat F_n(z)|= M_{\lambda}.
\end{equation*}
\end{theoremprime}

In particular, numerical experiments indicate that
\begin{equation*}
M_{1/2}=\frac12\sup_{y\in\mathbb R}
|1+\operatorname{erf}(\sqrt{iy})|
\approx1.17066,
\end{equation*}
with the maximum attained at $y_{*} \approx \pm 2.32725$.

\section*{An integral representation of the Mittag-Leffler function}

For $0<\lambda<2$, set
\begin{equation*}
H_\lambda(y):=\frac{\lambda\sin(\pi\lambda)}{\pi}
\int_0^\infty\frac{e^{-iys}s^{\lambda-1}}
{s^{2\lambda}-2\cos(\pi\lambda)s^\lambda+1}\,ds,\qquad y\in\mathbb R.
\end{equation*}
Simon's formulas~\cite[(3.4) and (3.6)]{4} yield
\begin{equation*}
\lambda E_\lambda((iy)^\lambda)=e^{iy}-H_\lambda(y),\qquad
M_\lambda=\sup_{y\in\mathbb R}|e^{iy}-H_\lambda(y)|.
\end{equation*}
For $\lambda=1$ these identities follow from $E_1(z)=e^z$ and $H_1\equiv0$.
For $\lambda\ne1$, we extend the corresponding identity of Simon analytically
from the positive real axis to the half-plane $\operatorname{Re}x>0$.
The integrand is $O(s^{\lambda-1})$ at the origin and $O(s^{-\lambda-1})$ at infinity,
uniformly for $\operatorname{Re}x>0$, since $|e^{-xs}|\leqslant1$.
Thus, we may set $x=\varepsilon+iy$ and let $\varepsilon\to0+$ under the
integral sign by dominated convergence.

For $1\leqslant\lambda<2$, the prefactor in the definition of $H_\lambda$
is nonpositive. Since $E_\lambda(0)=1$, we obtain
\begin{equation*}
|H_\lambda(y)|\leqslant-H_\lambda(0)=\lambda-1.
\end{equation*}
Hence $|e^{iy}-H_\lambda(y)|\leqslant\lambda$, with equality at $y=0$.
It follows that $M_\lambda=\lambda$.

\section*{Proof of Theorem~1\texorpdfstring{\ensuremath{^{\prime}}}{′}}
Throughout this proof and in Lemmas~\lemnum{1}--\lemnum{5} we assume that $0<\lambda<1$.

For $x<\theta<x+2\pi$, set
\begin{equation*}
v_\theta(t):=\arg\bigl(\psi(e^{it})-\psi(e^{i\theta})\bigr),
\qquad t\in[x,\theta)\cup(\theta,x+2\pi],
\end{equation*}
choosing continuous branches of the argument on the two intervals so that
$v_\theta(x+2\pi)-v_\theta(x)=2\pi$.
The curve $\Gamma$ has \emph{bounded secant variation}
($\mathrm{BSV}$) if, for every $\theta$, the function $v_\theta$
has bounded variation on $[x,\theta)\cup(\theta,x+2\pi]$~\cite[p.~7]{1}.
By Gaier's theorem~\cite[Theorem~4]{5}, every piecewise Dini-smooth Jordan
curve belongs to this class.

We set $v_\theta(\theta)=v_\theta(\theta+)$ and use Pommerenke's
representation~\cite[Theorem~3]{1}, which goes back to~\cite[(3.10)]{6}:
\begin{equation}\label{eq:1}
\widehat{F}_{n}(\psi(e^{i\theta})) = \frac{1}{\pi} \int\limits_{x}^{x+2\pi} e^{i n t} \ d v_{\theta}(t), \qquad n \geqslant 1.
\end{equation}

The key idea is to study the Faber polynomials near the corner on the scale
$1/n$ in the angular variable of the exterior map. The following lemma gives
the corresponding uniform asymptotics.

\begin{lemma}[\proofpage{1}]\label{lem:1}
Under the assumptions and with the notation of \theoremprimeRef{}, we have
\begin{equation}\label{eq:2}
\lim_{\delta\to0+} \mathop{\overline{\lim}}\limits_{n \to \infty}
\sup_{|y| \leqslant n\delta}
\left|
\widehat F_n\!\left(
\psi(e^{i(\theta_0+y/n)})
\right)
-e^{in\theta_0}\bigl(e^{iy}-H_\lambda(y)\bigr)
\right|=0.
\end{equation}
\end{lemma}

The first assertion follows from~\eqref{eq:2} and the identity
$e^{iy}-H_\lambda(y)=\lambda E_\lambda((iy)^\lambda)$.
Indeed, for each $\delta>0$, any fixed compact subset of $\mathbb R$
lies in $[-n\delta,n\delta]$ for all sufficiently large $n$.

Now set
$$
\begin{aligned}
E(\delta) &:= \varlimsup_{n \to \infty}
\sup_{|y| \leqslant n\delta}
\left|
\widehat F_n\!\left(
\psi(e^{i(\theta_0+y/n)})
\right)
-e^{in\theta_0}\bigl(e^{iy}-H_\lambda(y)\bigr)
\right|, \\
B_{n}(\delta) &:= \sup_{|y| \leqslant n\delta} |e^{iy} - H_{\lambda}(y)|,\\
\mathcal{F}_n(\delta) &:=\sup_{|y|\leqslant n\delta} \left|\widehat F_n\left(\psi(e^{i(\theta_0+y/n)})\right)\right|.
\end{aligned}
$$
For each $\delta>0$, we have $B_n(\delta)\to M_\lambda$ as $n\to\infty$.
The triangle inequality therefore gives
\begin{equation}\label{eq:3}
M_\lambda-E(\delta)
\leqslant \varliminf_{n\to\infty}\mathcal F_n(\delta)
\leqslant \varlimsup_{n\to\infty}\mathcal F_n(\delta)
\leqslant M_\lambda+E(\delta).
\end{equation}

Fix $\rho>0$ so small that $K_\rho=\Gamma\cap\overline D(z_0,\rho)$
contains no other corners. For sufficiently small $\delta>0$, the arc
over which the supremum defining $\mathcal F_n(\delta)$ is taken lies in $K_\rho$.
The part of $K_\rho$ outside the open arc is compact and contains no corners.
Hence $|\widehat F_n|\to1$ uniformly there by \theorema.
Since $M_\lambda>1$ by \lemfirst{6}, estimate~\eqref{eq:3} remains valid with
$\mathcal F_n(\delta)$ replaced by $\|\widehat F_n\|_{K_\rho}$.
Letting $\delta\to0+$ and applying \lemref{1}, we obtain
\begin{equation*}
\lim_{n\to\infty}\|\widehat F_n\|_{K_\rho}=M_\lambda.
\tag*{\qedsymbol}
\end{equation*}

\section*{Proof of Theorem 1}

For $0<\lambda<1$, the bounds on $M_\lambda$ follow from \lemref{6}.
For $1\leqslant\lambda<2$, we have already shown that $M_\lambda=\lambda$.

Set $K_{j,\rho}=\Gamma\cap\overline D(z_j,\rho)$. We claim that for all
sufficiently small $\rho>0$,
\begin{equation*}
\lim_{n\to\infty}\|\widehat F_n\|_{K_{j,\rho}}=M_{\lambda_j}, \qquad j = 1,\dots, l.
\end{equation*}
For $\lambda_j<1$ this is \theoremprimeRef{}. Suppose that $\lambda_j\geqslant1$
and that $K_{j,\rho}$ contains no other corners. For sufficiently small $\delta>0$
and every $\psi(e^{i\theta})\in K_{j,\rho}$, the arc given by $|t-\theta|<\delta$
contains no corner other than possibly $z_j$. Thus in~\cite[(3.19)--(3.22)]{1}
we may use $\Lambda_j=\lambda_j$ in place of $\Lambda$.
The contribution from the rest of the curve tends to zero uniformly
by~\cite[(2.10)]{1}, so
$\varlimsup\limits_{n\to\infty}\|\widehat F_n\|_{K_{j,\rho}}\leqslant\lambda_j$.
The reverse inequality for the limit inferior follows from
$|\widehat F_n(z_j)|\to\lambda_j$ by \theorema.

Choose $\rho>0$ small enough for this conclusion to hold at every corner.
On the compact set $\Gamma\setminus\bigcup_{j=1}^l D(z_j,\rho)$,
we have $|\widehat F_n|\to1$ uniformly by \theorema.
Since $M_{\lambda_j}\geqslant1$, we obtain
\begin{equation*}
\lim_{n\to\infty}\|\widehat F_n\|_\Gamma=\max_{1\leqslant j\leqslant l}M_{\lambda_j}.
\tag*{\qedsymbol}
\end{equation*}

\section*{Proof of \texorpdfstring{\lemref{1}}{Lemma 1}}\label{proof:1}
Recall that $z_0\in\Gamma$ is a corner with exterior angle $\lambda\pi$,
where $0<\lambda<1$, and that $\psi=\widehat\Phi^{-1}$ is the inverse
exterior map. Let $\theta_0\in\mathbb R$ be such that
\begin{equation*}
\psi(e^{i\theta_0})=z_0.
\end{equation*}

The proof proceeds in three steps.

\begin{enumerate}
\item Isolate the atom of the measure in Pommerenke's integral representation~\eqref{eq:1}.
\item Split the integral into a local part and a remainder. For fixed $\delta>0$,
the remainder tends to zero uniformly as $n\to\infty$.
\item Split the local integral into contributions from the two sides of the corner.
By \lemfirst{4}, the contribution from the arc containing the observation point tends to zero
uniformly as $\delta\to0+$. It remains to study the opposite side.
\end{enumerate}

Up to this point we follow the proof of \theorema. The authors then
use~\cite[Lemma~4]{1} to bound the contribution from the opposite side by the
total variation of the argument~\cite[(3.20)]{1}. Here we use the asymptotics
of the conformal map near the corner (\lemref{2}, \proofpage{2}) to isolate the leading term
of the density and show that the remainder tends to zero uniformly in the
$L^1$ norm (\lemref{3}, \proofpage{3}). This allows us to retain the oscillations of the integrand
and derive precise local asymptotics.

Since $\Gamma$ has only finitely many corners, we may choose $\delta>0$
so small that $\psi(e^{it})$ lies on a smooth arc whenever
$0<|t-\theta_0|<2\delta$.

Fix $n$ and $y$ such that $0 < |y| \leqslant n\delta$.
Set
\begin{equation*}
h = \frac{|y|}{n},\qquad
\sigma = \operatorname{sgn}y,\qquad
\theta_{n} = \theta_0+\sigma h.
\end{equation*}
Then $0<h \leqslant \delta$, and the point $z_n=\psi(e^{i\theta_{n}})$
lies on a smooth arc and differs from $z_0$.

In~\eqref{eq:1} take $x=\theta_n-\delta$. Then
\begin{equation*}
v_{\theta_{n}}(t) = \arg(\psi(e^{it}) - z_{n}).
\end{equation*}

Since the curve is smooth near $z_n$,
\begin{equation*}
v_{\theta_n}(\theta_n+)-v_{\theta_n}(\theta_n-)=\pi.
\end{equation*}
Formula~\cite[(2.8)]{1} and the expression for the density that follows it yield
\begin{equation}\label{eq:4}
dv_{\theta_{n}} = d \tilde{v}_{\theta_{n}} + \pi \delta_{\theta_{n}},
\end{equation}
where $\delta_{\theta_n}$ is the unit point mass at $\theta_n$ and $d\tilde v_{\theta_n}$
is absolutely continuous with
\begin{equation}\label{eq:5}
d\tilde{v}_{\theta_{n}}(t) = \operatorname{Re}\left( \frac{e^{it} \psi'(e^{it})}{\psi(e^{it})-\psi(e^{i\theta_{n}})} \right) \ dt.
\end{equation}

The contribution of the atom $\pi\delta_{\theta_n}$ to~\eqref{eq:1} is $e^{in\theta_n}=e^{in\theta_0}e^{iy}$.
Splitting the period at $\theta_n+\delta$ and using~\eqref{eq:1} and~\eqref{eq:4}, we obtain
\begin{equation}\label{eq:6}
\widehat F_n(z_n)=e^{in\theta_n}+I_{\delta,n}+R_{\delta,n}(\theta_n),
\end{equation}
where
\begin{equation*}
\begin{aligned}
I_{\delta,n}&:=\frac1\pi\int_{\theta_n-\delta}^{\theta_n+\delta}e^{int}\,d\tilde v_{\theta_n}(t),\\
R_{\delta,n}(\theta)&:=\frac1\pi\int_{\theta+\delta}^{\theta-\delta+2\pi}e^{int}\,dv_\theta(t).
\end{aligned}
\end{equation*}
By~\cite[Lemma~1(i), (2.10)]{1}, for each sufficiently small fixed $\delta>0$,
the remainder $R_{\delta,n}(\theta)$ tends to zero as $n\to\infty$ uniformly in
$\theta\in[0,2\pi)$. It remains to consider $I_{\delta,n}$. As we shall see in
Lemmas~\lemnum{2} and~\lemnum{3}, the asymptotic behavior of $\psi$ near the corner leads to
the following functions:
\begin{equation*}
p_\lambda(r,h):=
\frac{\lambda\sin(\pi\lambda)\,r^{\lambda-1}h^\lambda}
{r^{2\lambda}-2\cos(\pi\lambda)\,r^\lambda h^\lambda+h^{2\lambda}},
\qquad r,h>0,
\end{equation*}
\begin{equation*}
k_\lambda(s):=
\frac{\lambda\sin(\pi\lambda)\,s^{\lambda-1}}
{s^{2\lambda}-2\cos(\pi\lambda)\,s^\lambda+1},
\qquad s>0.
\end{equation*}
The two functions are related by the scaling identity
\begin{equation}\label{eq:7}
h \cdot p_{\lambda}(hs,h) = k_{\lambda}(s).
\end{equation}

For $\sigma\in\{-1,+1\}$ and $0<h\leqslant\delta$, set, wherever the right-hand side is defined,
\begin{equation}\label{eq:8}
q_{\sigma,h}(t):=\operatorname{Re}
\frac{e^{it}\psi'(e^{it})}
{\psi(e^{it})-\psi(e^{i(\theta_0+\sigma h)})}.
\end{equation}
Then~\eqref{eq:5} gives $d\tilde v_{\theta_n}(t)=q_{\sigma,h}(t)\,dt$.

Split the interval of integration in $I_{\delta,n}$ at $\theta_0$ into
\begin{equation*}
U_{-1}:=(\theta_n-\delta,\theta_0),\qquad
U_{+1}:=(\theta_0,\theta_n+\delta).
\end{equation*}
Since $\sigma = \operatorname{sgn}(\theta_n - \theta_0)$, we have $\theta_n \in U_{\sigma}$. Under the substitution $t=\theta_0+\sigma r$, the interval $U_{\sigma}$ corresponds to
$0<r<\delta+h\leqslant2\delta$. Hence
\begin{equation}\label{eq:9}
\left|\frac1\pi\int_{U_\sigma}e^{int}q_{\sigma,h}(t)\,dt\right|
\leqslant\frac1\pi\int_{(0,2\delta)\setminus\{h\}}
|q_{\sigma,h}(\theta_0+\sigma r)|\,dr.
\end{equation}

On the opposite side $U_{-\sigma}$, set $t=\theta_0-\sigma r$. Then $0<r<\delta-h$ and
$e^{int}=e^{in\theta_0}e^{-iyr/h}$. When $h=\delta$, the interval $U_{-\sigma}$ is empty. To isolate the leading term
$-p_\lambda(r,h)$, set
\begin{equation}\label{eq:10}
E_{\delta,n}(y):=\frac{e^{in\theta_0}}{\pi}
\int_0^{\delta-h}e^{-iyr/h}
\bigl(q_{\sigma,h}(\theta_0-\sigma r)+p_\lambda(r,h)\bigr)\,dr.
\end{equation}
Set
\begin{equation*}
S=S_{\delta,n}(y):=\frac{\delta-h}{h}=\frac{n\delta}{|y|}-1.
\end{equation*}
Substituting $r=hs$ and using~\eqref{eq:7}, we obtain
\begin{equation}\label{eq:11}
\frac1\pi\int_{U_{-\sigma}}e^{int}q_{\sigma,h}(t)\,dt
=-\frac{e^{in\theta_0}}{\pi}\int_0^S e^{-iys}k_\lambda(s)\,ds
+E_{\delta,n}(y).
\end{equation}

Substituting~\eqref{eq:11} into~\eqref{eq:6} and noting that
\begin{equation*}
e^{in\theta_n}=e^{in\theta_0}e^{iy},\qquad
H_\lambda(y)=\frac1\pi\int_0^\infty e^{-iys}k_\lambda(s)\,ds,
\end{equation*}
we obtain
\begin{equation}\label{eq:12}
\begin{aligned}
&\widehat F_n(z_n)-e^{in\theta_0}\bigl(e^{iy}-H_\lambda(y)\bigr)\\
&\qquad=\frac{e^{in\theta_0}}{\pi}
\int_{S_{\delta,n}(y)}^\infty e^{-iys}k_\lambda(s)\,ds\\
&\qquad\quad+E_{\delta,n}(y)+R_{\delta,n}(\theta_n)
+\frac1\pi\int_{U_\sigma}e^{int}q_{\sigma,h}(t)\,dt.
\end{aligned}
\end{equation}

It follows from~\eqref{eq:10} that
\begin{equation*}
|E_{\delta,n}(y)|\leqslant
\frac1\pi\int_0^\delta
\left|q_{\sigma,h}(\theta_0-\sigma r)+p_\lambda(r,h)\right|\,dr.
\end{equation*}
By Lemmas~\lemnum{3} and~\lemnum{4}, the right-hand sides of this estimate and of~\eqref{eq:9} tend to zero
as $\delta\to0+$, uniformly in $0<h\leqslant\delta$ and for both signs of $\sigma$.

For each sufficiently small fixed $\delta>0$, the first term on the right of~\eqref{eq:12} tends to zero
as $n\to\infty$ uniformly in $0<|y|\leqslant n\delta$ by~\eqref{eq:21} of \lemfirst{5}. Moreover, as
noted after~\eqref{eq:6},
\begin{equation*}
\sup_{\theta\in[0,2\pi)}|R_{\delta,n}(\theta)|\longrightarrow0,
\qquad n\to\infty.
\end{equation*}

Taking the supremum of the absolute value in~\eqref{eq:12} over $0<|y|\leqslant n\delta$, then the upper limit as
$n\to\infty$, and finally the limit as $\delta\to0+$, we obtain
\begin{equation}\label{eq:13}
\lim_{\delta\to0+}\mathop{\overline{\lim}}\limits_{n\to\infty}
\sup_{0<|y|\leqslant n\delta}
\left|
\widehat F_n\!\left(\psi(e^{i(\theta_0+y/n)})\right)
-e^{in\theta_0}\bigl(e^{iy}-H_\lambda(y)\bigr)
\right|=0.
\end{equation}

By \lemref{5}, $k_\lambda$ is integrable. The dominated convergence theorem therefore
implies that $H_\lambda$ is continuous at zero. Since $\widehat F_n$ and the boundary
map $\psi$ are also continuous, for each $n$ and $\delta>0$ the inclusion of $y=0$
leaves the supremum in~\eqref{eq:13} unchanged. This proves~\eqref{eq:2}.\qed

\section*{Auxiliary lemmas}

Write $z_\pm(r)=\psi(e^{i(\theta_0\pm r)})$.

\begin{lemma}\label{lem:2}
There exists $a\ne0$ such that, as $r\to0+$,
\begin{equation*}
\begin{aligned} z_-(r)&=z_0+ar^\lambda+o(r^\lambda),\\ z_+(r)&=z_0+ae^{i\pi\lambda}r^\lambda+o(r^\lambda),\\ z_-'(r)&=\lambda ar^{\lambda-1}+o(r^{\lambda-1}),\\ z_+'(r)&=\lambda ae^{i\pi\lambda}r^{\lambda-1} +o(r^{\lambda-1}). \end{aligned}
\end{equation*}
\end{lemma}

\begin{proof}\leavevmode\phantomsection\label{proof:2}%
Set
\begin{equation*}
f(z) = \psi\left( \frac{1}{z} \right), \qquad \zeta = e^{-i\theta_{0}}.
\end{equation*}
Then $f$ maps $\mathbb{D}$ onto the exterior of $K$, and $f(\zeta)= \psi(e^{i\theta_{0}})=z_{0}$.

For both powers of $z-\zeta$ in~\eqref{eq:14}, we use the same branch
of $\log(z-\zeta)$ for $z\in\mathbb D$.
Applying Pommerenke's theorem to $f$~\cite[Theorem~3.9]{7}, we find that the functions
\begin{equation}\label{eq:14}
\frac{f(z)-f(\zeta)}{(z-\zeta)^\lambda} \qquad \text{and} \qquad \frac{f'(z)}{(z-\zeta)^{\lambda-1}}
\end{equation}
are continuous, finite, and nonzero on $\overline{\mathbb{D}} \cap D(\zeta,\rho)$
for some $\rho > 0$.

In particular, there are constants $A, B \neq 0$ such that, as
$z \to \zeta, z \in \overline{\mathbb{D}}$
\begin{equation}\label{eq:15}
\begin{aligned}
&f(z) - z_0 = A(z-\zeta)^\lambda + o(|z-\zeta|^\lambda), \\
&f'(z) = B(z-\zeta)^{\lambda-1} +o(|z-\zeta|^{\lambda-1}).
\end{aligned}
\end{equation}

Set $v=-\zeta$. Integrating the second relation in~\eqref{eq:15} along the radius gives
\begin{equation*}
f(\zeta+tv)-f(\zeta)
=\int_0^t vf'(\zeta+uv)\,du
=\frac B\lambda v^\lambda t^\lambda+o(t^\lambda).
\end{equation*}
Comparison with the first relation in~\eqref{eq:15} yields $B=\lambda A$.

Set $c=i\zeta$. Choosing the branch of the argument consistent with~\eqref{eq:14},
we obtain, for $\alpha\in\{\lambda,\lambda-1\}$ as $r\to0+$,
\begin{equation*}
\begin{aligned}
(\zeta e^{ir}-\zeta)^\alpha &=c^\alpha r^\alpha(1+O(r)),\\
(\zeta e^{-ir}-\zeta)^\alpha &=c^\alpha e^{i\pi\alpha}r^\alpha(1+O(r)).
\end{aligned}
\end{equation*}

Since $f'$ extends continuously to the open arcs of the unit circle adjacent to $\zeta$,
for all sufficiently small $r>0$ we have
\begin{equation*}
z_\pm(r)=f(\zeta e^{\mp ir}),\qquad
z_\pm'(r)=\mp ce^{\mp ir}f'(\zeta e^{\mp ir}).
\end{equation*}
Applying~\eqref{eq:15} and using $B=\lambda A$ and
$-e^{i\pi(\lambda-1)}=e^{i\pi\lambda}$, we obtain the assertion with $a=Ac^\lambda\ne0$.
\end{proof}

\begin{lemma}\label{lem:3}
For each $\sigma\in\{-1,+1\}$, on the side of the corner opposite
$z_\sigma(h)$ we have
\begin{equation}\label{eq:16}
\lim_{\delta\to0+}\sup_{0<h\leqslant\delta}\int_0^\delta
\left|q_{\sigma,h}(\theta_0-\sigma r)+p_\lambda(r,h)\right|\,dr=0.
\end{equation}
\end{lemma}

\begin{proof}\leavevmode\phantomsection\label{proof:3}%
It suffices to consider $\sigma=+1$. Translate the origin to the corner so that
$z_0=0$. By \lemref{2},
\begin{equation}\label{eq:17}
\begin{aligned}
z_-(r)&=ar^\lambda+o(r^\lambda),\\
z_+(h)&=ae^{i\pi\lambda}h^\lambda+o(h^\lambda),\\
z_-'(r)&=\lambda ar^{\lambda-1}+o(r^{\lambda-1}).
\end{aligned}
\end{equation}
From~\eqref{eq:8} we obtain
\begin{equation}\label{eq:18}
q_{+,h}(\theta_0-r)
=-\operatorname{Im}\frac{z_-'(r)}{z_-(r)-z_+(h)}.
\end{equation}

Set
\begin{equation*}
d(r,h):=r^\lambda-e^{i\pi\lambda}h^\lambda,\qquad
\Delta(r,h):=|d(r,h)|^2.
\end{equation*}
Since $|d(r,h)|\geqslant\sin(\pi\lambda/2)(r^\lambda+h^\lambda)$, it follows from~\eqref{eq:17} that
\begin{equation}\label{eq:19}
|z_-(r)-z_+(h)|^2=|a|^2\Delta(r,h)(1+o(1)),
\end{equation}
where here and below $o(1)\to0$ as $\delta\to0+$ uniformly for $0<r,h\leqslant\delta$.

Multiplying the numerator and denominator in~\eqref{eq:18} by $\overline{z_-(r)-z_+(h)}$, we obtain
\begin{equation*}
\begin{aligned}
q_{+,h}(\theta_0-r)
&=\frac{\operatorname{Im}\bigl(z_-'(r)\overline{z_+(h)}\bigr)}
{|z_-(r)-z_+(h)|^2}\\
&\quad-\frac{|z_-(r)|^2}{|z_-(r)-z_+(h)|^2}
\operatorname{Im}\frac{z_-'(r)}{z_-(r)}.
\end{aligned}
\end{equation*}
By~\eqref{eq:17} and~\eqref{eq:19}, the first term equals
\begin{equation*}
-\frac{\lambda\sin(\pi\lambda)\,r^{\lambda-1}h^\lambda}
{\Delta(r,h)}(1+o(1))
=-p_\lambda(r,h)(1+o(1)).
\end{equation*}
In the second term, the factor multiplying the imaginary part is uniformly bounded by~\eqref{eq:19}. Since
$\Gamma\in\mathrm{BSV}$, the function $r\mapsto\arg z_-(r)$ has bounded variation. Hence
\begin{equation*}
\operatorname{Im}\frac{z_-'(r)}{z_-(r)}
=\frac{d}{dr}\arg z_-(r)\in L^1(0,\delta).
\end{equation*}

Finally, by~\eqref{eq:7},
\begin{equation*}
\int_0^\delta p_\lambda(r,h)\,dr
=\int_0^{\delta/h} k_\lambda(s)\,ds
\leqslant\int_0^\infty k_\lambda(s)\,ds<\infty
\end{equation*}
by \lemref{5}. Thus
\begin{equation*}
\sup_{0<h\leqslant\delta}\int_0^\delta
\left|q_{+,h}(\theta_0-r)+p_\lambda(r,h)\right|\,dr
\leqslant o(1)+C\int_0^\delta
\left|\frac{d}{dr}\arg z_-(r)\right|\,dr
\longrightarrow0.
\end{equation*}
For $\sigma=-1$, the roles of $z_-$ and $z_+$ are interchanged and the sign in front of the imaginary part in~\eqref{eq:18} is positive.
Since $\operatorname{Im}e^{i\pi\lambda}=\sin(\pi\lambda)$, the first term is again
$-p_\lambda(r,h)(1+o(1))$.
\end{proof}

\begin{lemma}\label{lem:4}
For each $\sigma\in\{-1,+1\}$, on the side of the corner containing
$z_\sigma(h)$ we have
\begin{equation*}
\lim\limits_{\delta \to 0+}\ \sup_{0<h\leqslant\delta}
\int\limits_{(0,2\delta)\setminus\{h\}}
|q_{\sigma,h}(\theta_0+\sigma r)|\,dr=0.
\end{equation*}
\end{lemma}

\begin{proof}\leavevmode\phantomsection\label{proof:4}%
Set $t=\theta_0+\sigma r$ and $z_\sigma(r)=\psi(e^{it})$. On each side, measure the arc length
$\ell_\sigma(r)$ from the corner $z_0$.
Then the arc length parameter $s=\ell_\sigma(r)$ increases with $r$, and
$z_\sigma(r)=\gamma_\sigma(s)$, where $|\gamma_\sigma'(s)|=1$. The reference point corresponds to
$s_0=\ell_\sigma(h)$. Since for $r>0$
\begin{equation*}
\gamma_\sigma'(s)\,\ell_\sigma'(r)=\sigma i e^{it}\psi'(e^{it}),
\end{equation*}
the definition of $q_{\sigma,h}$ gives, for $r\ne h$,
\begin{equation*}
q_{\sigma,h}(\theta_0+\sigma r)
=\sigma\,\ell_\sigma'(r)\,
\operatorname{Im}\frac{\gamma_\sigma'(s)}{\gamma_\sigma(s)-\gamma_\sigma(s_0)}.
\end{equation*}

Set $L=\ell_\sigma(2\delta)$. Changing variables on either side of $h$ gives
\begin{equation*}
\int\limits_{(0,2\delta)\setminus\{h\}} |q_{\sigma,h}(\theta_0+\sigma r)|\,dr
=\int\limits_{(0,L)\setminus\{s_0\}}
\left|\operatorname{Im}\frac{\gamma_\sigma'(s)}{\gamma_\sigma(s)-\gamma_\sigma(s_0)}\right|\,ds.
\end{equation*}

Split the integral at $s_0$ and set $u=|s-s_0|$ in each part. To the left of $s_0$,
$u$ ranges from $0$ to $s_0$, and to the right it ranges from $0$ to $L-s_0$. Both lengths are at most
$L$, so for sufficiently small $L$ the estimate in the proof of~\cite[Lemma~2]{1} yields
\begin{equation*}
\int\limits_{(0,L)\setminus\{s_0\}}
\left|\operatorname{Im}\frac{\gamma_\sigma'(s)}{\gamma_\sigma(s)-\gamma_\sigma(s_0)}\right|\,ds
\leqslant 8\int_{0}^{L}\frac{\omega_\sigma(u)}{u}\,du,
\end{equation*}

where $\omega_{\sigma}(u)$ is the modulus of continuity of $\gamma_\sigma'$.

As noted in~\cite[p.~11]{1}, the derivative of the arc-length parametrization
also satisfies the Dini condition. Hence
\begin{equation*}
\lim_{L \to 0+} \int_0^L\frac{\omega_\sigma(u)}{u}\,du = 0.
\end{equation*}

The bound is independent of $h \in (0,\delta]$. Consequently,
\begin{equation*}
\lim\limits_{\delta \to 0+}\ \sup_{0<h\leqslant\delta}
\int\limits_{(0,2\delta)\setminus\{h\}}
|q_{\sigma,h}(\theta_0+\sigma r)|\,dr=0.
\qedhere
\end{equation*}
\end{proof}

\begin{lemma}\label{lem:5}
For $\lambda \in (0,1)$, the function $k_\lambda$ is integrable on $(0,\infty)$ and satisfies
\begin{equation}\label{eq:20}
\lim_{y\to\infty}
\sup_{S \geqslant 0}
\left|\int_S^\infty e^{-iys}k_\lambda(s)\,ds\right|=0,
\end{equation}
and, for every fixed $\delta > 0$,
\begin{equation}\label{eq:21}
\lim_{n\to\infty}
\sup_{0<|y|\leqslant n\delta} \left| \int_{\frac{\delta n}{|y|}-1}^\infty e^{-iys}k_\lambda(s)\,ds\right|=0.
\end{equation}
\end{lemma}

\begin{proof}\leavevmode\phantomsection\label{proof:5}%
Clearly, $k_\lambda$ is positive. The estimates
\begin{equation*}
k_\lambda(s)=
\begin{cases}
O(s^{\lambda-1}),&s\to0+,\\
O(s^{-\lambda-1}),&s\to\infty
\end{cases}
\end{equation*}
imply that $k_{\lambda}$ is integrable on $(0,\infty)$.

Fix $\varepsilon>0$. Then $k_{\lambda} \in C^1[\varepsilon,\infty)$ and
\begin{equation*}
k_\lambda(s)\to0,\qquad s\to\infty,
\end{equation*}
and since $k_\lambda'(s)=O(s^{-\lambda-2})$,
\begin{equation*}
\int_\varepsilon^\infty |k_\lambda'(s)|\,ds<\infty.
\end{equation*}

For $y>0$, integration by parts gives
\begin{equation*}
\left|\int_S^\infty e^{-iys}k_\lambda(s)\,ds\right|
\leqslant
\frac{k_\lambda(S)+\displaystyle\int_S^\infty |k_\lambda'(s)|\,ds}{y}
\leqslant\frac{C_\varepsilon}{y},
\qquad S\geqslant\varepsilon.
\end{equation*}
Here $C_\varepsilon$ is independent of $S$ and $y$. For $0\leqslant S<\varepsilon$,
splitting the integral at $\varepsilon$ gives
\begin{equation*}
\sup_{S\geqslant0}
\left|\int_S^\infty e^{-iys}k_\lambda(s)\,ds\right|
\leqslant
\int_0^\varepsilon k_\lambda(s)\,ds
+\frac{C_\varepsilon}{y}.
\end{equation*}
Letting first $y\to\infty$ and then $\varepsilon\to0+$ proves~\eqref{eq:20}.

To prove~\eqref{eq:21}, fix $Y>0$ and take $n$ sufficiently large that
$n\delta\geqslant Y$. Split the range of $y$ into two parts,
\begin{equation*}
0 <|y| \leqslant Y, \qquad Y < |y|\leqslant n\delta.
\end{equation*}

In the first case,
\begin{equation*}
\frac{\delta n}{|y|}-1 \geqslant \frac{\delta n}{Y}-1\geqslant0.
\end{equation*}
Hence, since $k_\lambda > 0$,
\begin{equation*}
\sup_{0<|y|\leqslant Y}
\left|
\int_{\frac{\delta n}{|y|}-1}^\infty
e^{-iys}k_\lambda(s)\,ds
\right|
\ \leqslant
\int_{\frac{\delta n}{Y}-1}^\infty k_\lambda(s)\,ds
\ \xrightarrow[n\to\infty]{}0.
\end{equation*}

In the second case,
\begin{equation*}
\sup_{Y<|y|\leqslant n\delta}
\left|
\int_{\frac{\delta n}{|y|}-1}^\infty
e^{-iys}k_\lambda(s)\,ds
\right|
\leqslant
\sup_{\substack{|y|\geqslant Y\\S\geqslant0}}
\left|\int_S^\infty e^{-iys}k_\lambda(s)\,ds\right|.
\end{equation*}
Taking the upper limit as $n\to\infty$ and then letting $Y\to\infty$,
we use~\eqref{eq:20} and the fact that $k_\lambda$ is real-valued to obtain~\eqref{eq:21}.
\end{proof}

\begin{lemma}\label{lem:6}
For $0<\lambda\leqslant1/2$ we have $1<M_\lambda<3/2$,
and for $1/2<\lambda<1$ we have $1<M_\lambda<2-\lambda$.
\end{lemma}

\begin{proof}\leavevmode\phantomsection\label{proof:6}%
Set $g_\lambda(s)=\frac{1}{\pi}k_{\lambda}(s)$. Then
\begin{equation*}
H_\lambda(y)=\int_0^\infty e^{-iys}g_\lambda(s)\,ds.
\end{equation*}
Define
\begin{equation*}
\begin{aligned}
C_\lambda(y)&=\int_0^\infty g_\lambda(s)\cos(ys)\,ds, \\
S_\lambda(y)&=\int_0^\infty g_\lambda(s)\sin(ys)\,ds.
\end{aligned}
\end{equation*}
Thus
\begin{equation*}
H_\lambda(y)=C_\lambda(y)-iS_\lambda(y).
\end{equation*}
Set
\begin{equation}\label{eq:22}
D_{\lambda}(y)^2 :=|e^{iy}-H_\lambda(y)|^2 = (\cos y-C_\lambda(y))^2 + (\sin y+S_\lambda(y))^2.
\end{equation}
Since $C_{\lambda}(-y)=C_{\lambda}(y)$ and $S_{\lambda}(-y) = -S_{\lambda}(y)$, it suffices to
estimate $D_{\lambda}(y)^2$ for $y \geqslant 0$.

The substitution $u=s^\lambda$ gives
\begin{equation*}
g_\lambda(s)\,ds
=
\frac{\sin(\pi\lambda)}{\pi}
\frac{du}
{(u-\cos(\pi\lambda))^2+\sin^2(\pi\lambda)}.
\end{equation*}
Integration yields
\begin{equation*}
\int_0^\infty g_\lambda(s)\,ds=1-\lambda.
\end{equation*}
Hence for all $y \in \mathbb{R}$,
\begin{equation*}
|C_{\lambda}(y)| \leqslant 1- \lambda < 1 \qquad \text{and}  \qquad |S_{\lambda}(y)| \leqslant 1-\lambda < 1.
\end{equation*}

Suppose first that $1/2<\lambda<1$. Since $\cos(\pi\lambda)<0$, the numerator
in the expression for $g_\lambda$ is strictly decreasing and the denominator
is increasing. Pairing consecutive half-periods of the sine function gives
$S_\lambda(y)>0$ for $y>0$, so~\eqref{eq:22} yields $D_\lambda(\pi/2)>1$.
For $y\ne0$, the argument of $e^{-iys}$ is nonconstant, so
$|H_\lambda(y)|<1-\lambda$ and $D_\lambda(y)<2-\lambda$.
Moreover, $D_\lambda(0)=\lambda$ and, by \lemref{5}, $D_\lambda(y)\to1$ as $|y|\to\infty$.
Thus the continuous function $D_\lambda$ attains its maximum and $1<M_\lambda<2-\lambda$.

Now suppose that $0<\lambda\leqslant1/2$. Set
\begin{equation*}
t=\lambda\ln s,\qquad A=\cosh t-\cos(\pi\lambda),\qquad
u=\frac{\lambda\sinh t}{A}.
\end{equation*}
Writing $g_\lambda(s)=\lambda\sin(\pi\lambda)/(2\pi sA)$, we obtain
\begin{equation*}
\frac{s^2g_\lambda''(s)}{g_\lambda(s)}
=2+3u+2u^2-\frac{\lambda^2\cosh t}{A}
\geqslant\frac78-\frac14>0,
\end{equation*}
since
\begin{equation*}
\frac{\lambda^2\cosh t}{A}
\leqslant\frac{\lambda^2}{1-\cos(\pi\lambda)}
\leqslant\frac14.
\end{equation*}
The last bound follows from the inequality
$1-\cos(\pi\lambda)=2\sin^2(\pi\lambda/2)\geqslant4\lambda^2$.
Thus $g_\lambda$ is strictly convex on $(0,+\infty)$.

By~\cite[pp.~134--135]{8},
\begin{equation*}
C_{\lambda}(y) > 0, \qquad S_{\lambda}(y) > 0 \qquad \text{for } y > 0.
\end{equation*}
At $y=0$ we have $C_{\lambda}(0) > 0$ and $S_{\lambda}(0)=0$.

Split $S_{\lambda}$ into half-periods of the sine function:
\begin{equation*}
S_\lambda(y)=\int_0^\infty g_\lambda(s)\sin(ys)\,ds
=\sum_{k=0}^\infty A_k,
\end{equation*}
where
\begin{equation*}
A_k=\int\limits_{k\pi/y}^{(k+1)\pi/y} g_\lambda(s)\sin(ys)\,ds.
\end{equation*}
The terms $A_{k}$ alternate in sign and decrease in absolute value because
$g_{\lambda}(s) \to 0$ monotonically. Hence
\begin{equation*}
0<S_\lambda(y)
\leqslant
\int_0^{\pi/y}g_\lambda(s)\sin(ys)\,ds.
\end{equation*}

Similarly, for the cosine integral, each negative half-period offsets the following
positive half-period. Thus
\begin{equation}\label{eq:23}
0<C_\lambda(y)
\leqslant
\int_0^{\pi/(2y)}g_\lambda(s)\cos(ys)\,ds.
\end{equation}

Set
\begin{equation*}
g_{0}(s) := \lim_{\lambda \to 0+} g_{\lambda}(s) =\frac{1}{s\bigl((\ln s)^2+\pi^2\bigr)}.
\end{equation*}

By \lemfirst{7},
\begin{equation}\label{eq:24}
g_{\lambda}(s) < g_{0}(s), \qquad s > 0, \ \lambda \in (0, \tfrac{1}{2}].
\end{equation}

Using the substitution $t=ys$, we bound $S_{\lambda}(y)$ in terms of the sine integral,
\begin{equation*}
S_\lambda(y)
\leqslant
\int_0^\pi
\frac{\sin t}
{t((\ln(t/y))^2+\pi^2)}\,dt
\leqslant
\frac{\operatorname{Si}(\pi)}{\pi^2}.
\end{equation*}
Rounding up gives
\begin{equation}\label{eq:25}
0<S_{\lambda}(y) < 0.188, \qquad y > 0.
\end{equation}

From~\eqref{eq:23} and~\eqref{eq:24} we obtain
\begin{equation*}
\begin{aligned}
0<C_\lambda(y)
& \leqslant
\int_0^{\pi/(2y)}
g_\lambda(s)\cos(ys)\,ds
\leqslant
\int_0^{\pi/(2y)}g_0(s)\,ds.
\end{aligned}
\end{equation*}

Define
\begin{equation*}
M(y)
:=
\int_0^{\pi/(2y)}g_0(s)\,ds
=
\frac12+
\frac1\pi
\arctan\left(
\frac1\pi \ln \frac{\pi}{2y}
\right).
\end{equation*}
This function decreases on $(0,+\infty)$, and
\begin{equation}\label{eq:26}
\begin{aligned}
M(\pi / 3) &< 0.55, & M(2\pi / 3) &< 0.471, \\
M(7\pi / 10) &< 0.467, & M(3\pi / 4) &< 0.46,
\end{aligned}
\end{equation}
where all numerical bounds have been rounded up.

Combining~\eqref{eq:22} with the bounds in~\eqref{eq:25} and~\eqref{eq:26} gives
\begin{equation*}
\begin{array}{c|c}
\text{Range of } y & \text{Upper bound for } D_\lambda(y)^2\\
\hline
[0,\pi/3] & <1.361\\[0pt]
[\pi/3,\pi/2] & <1.714\\[0pt]
[\pi/2,2\pi/3] & <2.162\\[0pt]
[2\pi/3,7\pi/10] & <2.137\\[0pt]
[7\pi/10,3\pi/4] & <2.219\\[0pt]
[3\pi/4,+\infty) & <2.241
\end{array}
\end{equation*}
For the last row, we use the triangle inequality for $y\geqslant3\pi/4$:
\begin{equation*}
D_\lambda(y)^2
\leqslant \bigl(1+|H_\lambda(y)|\bigr)^2
\leqslant \bigl(1+\sqrt{0.46^2+0.188^2}\bigr)^2<2.241.
\end{equation*}

Thus
\begin{equation*}
D_{\lambda}(y)^2 < 2.241 < 2.25 = \frac{9}{4}, \qquad y \in \mathbb{R},
\end{equation*}
and hence
\begin{equation*}
M_{\lambda} =\sup_{y \in \mathbb{R}}|e^{iy}-H_\lambda(y)| <\frac32.
\end{equation*}

Since $D_{\lambda}(\pi) > 1$, we conclude that $1 < M_{\lambda}$.
\end{proof}

\begin{lemma}\label{lem:7}
\begin{equation*}
g_{\lambda}(s) < g_{0}(s), \qquad s > 0, \ \lambda \in (0, \tfrac{1}{2}].
\end{equation*}
\end{lemma}

\begin{proof}\leavevmode\phantomsection\label{proof:7}%
Since
\begin{equation*}
g_\lambda(s)= \frac{\lambda\sin(\pi\lambda)} {2\pi s\bigl(\cosh(\lambda\ln s)-\cos(\pi\lambda)\bigr)}, \qquad g_0(s)=\frac1{s\bigl((\ln s)^2+\pi^2\bigr)},
\end{equation*}

it suffices, after setting $t=\ln s$, to show that for every $t\in\mathbb R$
\begin{equation*}
2\pi\bigl(\cosh(\lambda t)-\cos(\pi\lambda)\bigr) >\lambda\sin(\pi\lambda)(t^2+\pi^2).
\end{equation*}
We use the elementary inequalities
\begin{equation*}
\begin{aligned}
\cosh u &\geqslant 1+\frac{u^2}{2}, && u\in\mathbb R,\\
1-\cos x &= \sin x\tan\frac x2>\frac{x\sin x}{2}, && 0<x\leqslant\frac{\pi}{2}.
\end{aligned}
\end{equation*}
Taking $u=\lambda t$ and $x=\pi\lambda$, we obtain
\begin{equation*}
\begin{aligned}
2\pi(\cosh(\lambda t)-\cos x) & \geqslant \pi\lambda^2t^2+2\pi(1-\cos x)\\
&> \pi\lambda^2t^2+\pi x\sin x \\
& \geqslant \lambda\sin x\,(t^2+\pi^2).
\end{aligned}
\end{equation*}
\end{proof}

\section*{AI usage}

The author used OpenAI's ChatGPT and Codex to search the literature,
check proofs written in natural language, and help prepare a Lean
formalization and the final version of the manuscript.
Codex identified the connection between $H_\lambda$ and the Mittag-Leffler
function. Codex also proved several intermediate technical results that
were omitted from the paper but helped shape the proofs of Lemmas~\lemnum{3} and~\lemnum{4}.
The author takes full responsibility for the
mathematical content and the final text.


\begin{thebibliography}{99}
\begin{otherlanguage}{english}

\bibitem{1}
E.~Mi\~na-D\'iaz, O.~Rubin, and A.~Wennman,
\emph{Norms of Chebyshev and Faber polynomials on curves with corners and cusps},
\href{https://arxiv.org/abs/2509.22588v1}{arXiv:2509.22588v1} (2025).

\bibitem{2}
I.~E.~Pritsker, \emph{On the local asymptotics of Faber polynomials},
Proc. Amer. Math. Soc. \textbf{127} (1999), no.~10, 2953--2960.

\bibitem{3}
E.~Mi\~na-D\'iaz, \emph{On the asymptotic behavior of Faber polynomials
for domains with piecewise analytic boundary},
Constr. Approx. \textbf{29} (2009), no.~3, 421--448,
\href{https://arxiv.org/abs/0706.1806}{arXiv:0706.1806}.

\bibitem{4}
T.~Simon, \emph{Mittag-Leffler functions and complete monotonicity},
\href{https://arxiv.org/abs/1312.4513v2}{arXiv:1312.4513v2} (2013).

\bibitem{5}
D.~Gaier, \emph{The Faber operator and its boundedness},
J.~Approx. Theory \textbf{101} (1999), no.~2, 265--277.

\bibitem{6}
Ch.~Pommerenke, \emph{\"Uber die Faberschen Polynome schlichter Funktionen},
Math.~Z. \textbf{85} (1964), 197--208.

\bibitem{7}
Ch.~Pommerenke, \emph{Boundary Behaviour of Conformal Maps},
Springer-Verlag, Berlin, Heidelberg, 1992.

\bibitem{8}
E.\,O.~Tuck, \emph{On positivity of Fourier transforms},
Bull. Austral. Math. Soc. \textbf{74} (2006), 133--138.

\end{otherlanguage}
\end{thebibliography}
\end{document}